\documentclass[11pt,letterpaper, reqno]{amsart}
\usepackage{amsmath,amssymb,mathtools,lmodern}
\usepackage[expansion=false]
{microtype}
\usepackage[colorlinks=true,citecolor=blue,linkcolor=blue,urlcolor=blue,bookmarksnumbered]{hyperref}
\newtheorem{theorem}{Theorem}[section]
\newtheorem{proposition}[theorem]{Proposition}
\newtheorem{lemma}[theorem]{Lemma}
\newtheorem{corollary}[theorem]{Corollary}
\theoremstyle{remark}
\newtheorem{remark}[theorem]{Remark}
\numberwithin{equation}{section}

\newcommand{\Fp}{\mathbb F_p}
\newcommand{\V}{\mathcal V}
\newcommand{\fall}[2]{(#1)_{\underline{#2}}}
\title[Paley cliques and bilinear character sums]{Breaking the square-root barrier for Paley cliques and bilinear character sums}
\author{Albert Cochrane}
\address{Department of Mathematics, Kansas State University, Manhattan, Kansas, USA}
\email{albertc@ksu.edu}

\begin{document}
\begin{abstract}
We prove that the clique number of the Paley graph $G_p$ is $O(p^{2/5})$.
We also show that no nontrivial multiplicative character is constant on $A+B$ for $A,B \subseteq \mathbb F_p$ of size at least $Cp^{2/5}$.
In both cases, this is the first improvement on the classical exponent $1/2$.
\end{abstract}
\maketitle

\section{Introduction}

Let $p$ be an odd prime and $\Fp$ denote the finite field of $p$ elements. For $p\equiv1\pmod4$, the Paley graph $G_p$ has vertex set $\Fp$, with two vertices adjacent if their difference is a nonzero square.
Its \emph{clique number} $\omega(G_p)$ is the largest size of a set of pairwise adjacent vertices.  
Estimating $\omega(G_p)$ is a classical problem in arithmetic combinatorics~\cite[\S2.8]{CL} that has also attracted interest in optimization and theoretical computer science (see, for instance,~\cite{Ban,KY}).
A central question, highlighted recently by Hunter, Pohoata, Verstraete and Zhang~\cite[p.~40]{HPVZ}, was whether one could obtain a power saving over the elementary bound $\omega(G_p)<\sqrt p$.

In this paper, we obtain such a saving by studying sumsets whose nonzero elements lie in a proper multiplicative subgroup of $\Fp^\times$. 
We first describe an application to bilinear character sums. Let $\chi$ be a nontrivial multiplicative character of $\Fp$, extended by $\chi(0)=0$.
For nonempty sets $A,B\subseteq\Fp$, write
\[
 S_\chi(A,B)=\sum_{a\in A}\sum_{b\in B}\chi(a+b).
\]
Equality in the trivial bound $|S_\chi(A,B)|\le |A||B|$ holds precisely when $\chi$ takes a single nonzero value on $A+B$, or equivalently, when $A+B$ lies in a coset of $\ker\chi$.
For the quadratic character, this means that the sums $a+b$ are either all nonzero squares or all nonsquares.
Hanson and Petridis~\cite[\S1]{HP} recall a folklore conjecture, possibly going back to Vinogradov, that for each fixed $\varepsilon>0$ and all sufficiently large $p$, equality is impossible whenever $|A|,|B|>p^\varepsilon$.
The classical estimate $|S_\chi(A,B)|\le\sqrt{p|A||B|}$, usually attributed to Vinogradov~\cite[Ch.~V, Ex.~8(c)]{Vin}, shows that $\varepsilon=1/2$ suffices, and this remained the best known exponent for arbitrary sets $A$ and $B$. 
Our first result lowers the threshold to $Cp^{2/5}$.

\begin{theorem}\label{thm:strict}
There is an absolute constant $C$ such that for every odd prime $p$, every nontrivial multiplicative character $\chi$ of $\Fp$ and all $A,B\subseteq\Fp$ with $|A|,|B|\ge Cp^{2/5}$, we have
\[
 |S_\chi(A,B)|<|A||B|.
\]
\end{theorem}

\begin{corollary}\label{cor:paley}
For every prime $p\equiv1\pmod4$ we have
\[
 \omega(G_p)\le Cp^{2/5}.
\]
\end{corollary}

We obtain both results from the following stronger statement.
In particular, one may take $C=10$ in both Theorem~\ref{thm:strict} and Corollary~\ref{cor:paley}.

\begin{proposition}\label{prop:subgroup}
Let $H$ be a proper subgroup of $\Fp^\times$ of index $k$ and order $t=(p-1)/k$, and let $A,B\subseteq\Fp$.
Suppose $A+B\subseteq H\cup\{0\}$.
Then
\begin{equation}\label{eq:contain}
 \min\{|A|,|B|\}<10t^{2/5}.
\end{equation}
\end{proposition}
To deduce Theorem~\ref{thm:strict}, suppose $\chi$ has order $k$.
If equality holds in the trivial bound for nonempty $A,B$, then $A+B\subseteq s\ker\chi$ for some $s\ne0$.
Applying~\eqref{eq:contain} to $s^{-1}A$ and $s^{-1}B$ with $H=\ker\chi$ shows that the threshold $Cp^{2/5}$ may be replaced by $10((p-1)/k)^{2/5}$.

To deduce Corollary~\ref{cor:paley}, let $H$ be the subgroup of nonzero squares.
For a clique $A$, we have $A-A\subseteq H\cup\{0\}$, and applying~\eqref{eq:contain} with $B=-A$ gives the sharper bound $\omega(G_p)<10((p-1)/2)^{2/5}$.

\begin{remark}
After the first version of this paper was posted, Hagi~\cite{H} proposed a higher-dimensional extension of our argument to obtain the bound $\omega(G_p)\le p^{1/3+o(1)}$.
\end{remark}

\subsection*{Notation}
Throughout, $H$ denotes a proper subgroup of $\Fp^\times$ of index $k$ and order $t=(p-1)/k$.
For sets $A,B\subseteq\Fp$, we write $A+B=\{a+b:a\in A,\,b\in B\}$ and $A-B=\{a-b:a\in A,\,b\in B\}$.
We write $B^2=B\times B$ for the Cartesian product of $B$, which we refer to as the grid.

\section{Background and outline of the proof}
Hanson and Petridis~\cite[Theorem~1.2 and Corollary~1.5]{HP} reduced the leading constant in the elementary bound $\omega(G_p)<\sqrt p$ from $1$ to $1/\sqrt{2}$.\footnote{
Kunisky~\cite[Theorem~1.1]{Kun} recently showed that the leading constant $1/\sqrt{2}$ in the clique bound can be lowered to $0.583$ for all sufficiently large $p$.}
Using Stepanov's method~\cite{Step}, they proved that if $A+B\subseteq H\cup\{0\}$, then
\begin{equation}\label{eq:hp}
 |A||B|-|A\cap(-B)|\le t.
\end{equation}
When $A+B\subseteq H$, this gives the sharp bound $|A||B|\le t$ (take $A=H$ and $B=\{0\}$).
For the clique number,~\eqref{eq:hp} yields
\[
\omega(G_p)\le(1+\sqrt{2p-1})/2.
\]

Di Benedetto, Solymosi and White~\cite[Corollary~2]{DBSW} recovered this bound by studying the directions determined by $A\times A$.
Kim, Yip and Yoo~\cite[discussion following (1.1)]{KYY} noted a refinement implicit in Kalmynin's work~\cite[Theorem~4]{Kalm}, and the author, Yip and Yoo~\cite[Corollary~4.6]{CYY} further sharpened the bound to $\omega(G_p)\le(1+\sqrt{2p-17})/2$ for $p>41$.

The proof of Proposition~\ref{prop:subgroup} draws on a key idea from this same work, namely the derivation of differential identities from the Hanson--Petridis polynomial $\Phi$ in the study of additive decompositions of multiplicative subgroups~\cite[Proposition~2.7 and \S3]{CYY}.
When $A+B=H$, the polynomial $\Phi$ has degree $t$ and a zero of multiplicity at least $|B|$ at each $a\in A$.
Since $|A||B|\ge |H|=t$, these zeros account for the entire degree.
Expanding the resulting factorization at each root gives local relations, which are then lifted to global differential identities using symmetry and degree bounds.

For a clique $A$ of size comparable to $p^{2/5}$, however, the prescribed multiplicity $|A|(|A|-1)$ is only of order $p^{4/5}$, well short of the degree $(p-1)/2$.
In Section~\ref{sec:force}, to obtain higher multiplicities, we return to the Taylor expansion underlying $\Phi$ and replace the single index $u\in B$ by a pair $(u,v)\in B^2 := B \times B$.
We form the product of the two series and multiply each coefficient by the $e^2$ monomials $u^iv^j$, $0\le i,j<e$.
A differential identity for the product reduces the mixed monomials at each positive order to pure powers and terms of lower order.
Consequently, at most $2e-1$ new terms are needed at each such order.
If~\eqref{eq:contain} fails, this saving allows us to construct a nonzero polynomial in $T,u,v$ whose prescribed zeros, for each fixed $(u,v)\in B^2$, have total multiplicity greater than its degree in $T$.
Thus every such specialization vanishes identically.

The broader strategy of our argument adapts the reverse Stepanov approach developed in~\cite[\S\S2--3 and Lemma~6.1]{CCS}.
There, to estimate $|H+H|$ over arbitrary finite fields, the nonzero auxiliary polynomial is designed to vanish identically upon restriction to a curve.
The resulting identity is then used to recover a rational function representing the inverse of a power of Frobenius on a large subset of $H$.

Here, the rational function $F$ in~\eqref{eq:aux} vanishes identically in $T$ for each pair $(u,v)\in B^2$.
By differentiating in $T$, we obtain many functions that vanish on the grid but are linearly independent before specialization.
A rank argument then yields a nontrivial relation with coefficients of low degree in $T$.
In Section~\ref{sec:local} we show that such a relation would force a nonzero Wronskian to have more zeros, counted with multiplicity, than its degree permits.

In short, we use the size of $A$ to force vanishing on $B^2$ (Proposition~\ref{prop:force}) and the size of $B$ to rule it out (Lemma~\ref{lem:grid}).
In Section~\ref{sec:proof} we then choose the parameters so that the two results apply simultaneously.
This contradiction proves Proposition~\ref{prop:subgroup} and hence Theorem~\ref{thm:strict} and Corollary~\ref{cor:paley}.

\section{Auxiliary polynomials and forced vanishing}\label{sec:force}

Let $A,B$ be nonempty subsets of $\Fp$ with $A+B\subseteq H\cup\{0\}$, and put $\alpha=|A|$, $\beta=|B|$.
Let $T$ be an indeterminate over $\Fp$.

Fix $a\in A$ and $u\in B$ with $a+u\ne0$, so that $(a+u)^{-t}=1$.
For any integer $J\ge1$, $T+u$ is invertible modulo $(T-a)^J$.
Then, the negative binomial expansion gives
\begin{align}
1&=(a+u)^{-t}=((T+u)-(T-a))^{-t}= (T+u)^{-t}\left(1-\frac {T-a}{T+u}\right)^{-t} \notag \\
 &\equiv \sum_{i=0}^{J-1}\gamma_i\,\frac{(T-a)^i}{(T+u)^{t+i}}\pmod{(T-a)^J},
 \qquad \gamma_i=\binom{t+i-1}{i}.\label{eq:one}
\end{align}
The key feature of~\eqref{eq:one} is that the dependence on $a$ is confined to the powers of $T-a$, while the coefficients are rational functions of $T+u$.
We first recover~\eqref{eq:hp} from this expansion, following the setup of~\cite[\S2]{CYY}.

\subsection{Recovering the Hanson--Petridis polynomial}

For $u\in B$ define the Lagrange weights
\[
 \lambda_u=\prod_{v\in B\setminus\{u\}}(u-v)^{-1}.
\]
Interpolating $(T+X)^i$ in $X$ at the points of $B$ and comparing coefficients of $X^{\beta-1}$ gives
\[
 \sum_{u\in B}\lambda_u(T+u)^i=
 \begin{cases}
 0& (0\le i<\beta-1),\\
 1& (i=\beta-1).
 \end{cases}
\]
Taking $i=\beta-1$ in the identity above, we have $\sum_{u\in B}\lambda_u(T+u)^{\beta-1}=1$.
Multiplying each summand by $(T+u)^t-1$ gives the Hanson--Petridis polynomial~\cite[\S2]{HP} (see also~\cite{CYY,Kalm,KYY,RT}, among others):
\[
 \Phi(T)
 =\sum_{u\in B}\lambda_u(T+u)^{\beta-1}
   \bigl((T+u)^t-1\bigr)
 =\sum_{u\in B}\lambda_u(T+u)^{t+\beta-1}-1.
\]

The polynomial $\Phi$ has degree exactly $t$.
Indeed, the coefficient of $T^{t+\beta-1-i}$ for $0\le i\le\beta-1$ is $\binom{t+\beta-1}{i}\sum_{u\in B}\lambda_u u^i$.
By the interpolation identities at $T=0$, this vanishes for $i<\beta-1$ and equals $\binom{t+\beta-1}{\beta-1}\ne0$ for $i=\beta-1$, since $\beta\le t+1$ and $2t<p$.

For $u\ne-a$, clearing denominators in~\eqref{eq:one} with $J=\beta$ gives
\[
 (T+u)^{t+\beta-1}\equiv\sum_{i=0}^{\beta-1}\gamma_i(T-a)^i(T+u)^{\beta-1-i}\pmod{(T-a)^\beta}.
\]
If $u=-a$, both sides are divisible by $(T-a)^{\beta-1}$.
Summing over $u$ with coefficients $\lambda_u$ reduces the right side to $1$, since the interpolation identities eliminate every term with $i>0$.
Thus $(T-a)^\beta\mid\Phi(T)$ for $a\in A\setminus(-B)$ and $(T-a)^{\beta-1}\mid\Phi(T)$ for $a\in A\cap(-B)$.
Counting multiplicities gives~\eqref{eq:hp}.
\subsection{The product expansion}\label{sec:two}

To obtain higher multiplicities at the points of $A$, we replace the single index $u\in B$ by a pair $(u,v)\in B\times B$ and multiply the corresponding series.

We first regard $u,v$ as indeterminates over $K=\Fp(T)$ and write $U=T+u$, $V=T+v$.
Evaluation on $B^2$ means specializing $u,v$ to elements of $B$ while leaving $T$ indeterminate.
In particular, $U,V$ remain nonzero in $K$.
Define the generating function $w(Z)$ and its coefficients $W_r$ by
\begin{equation}\label{eq:tay}
 w(Z):=\frac1{(U-Z)^t(V-Z)^t}=\sum_{r\ge0} W_r Z^r,
 \qquad W_r=(UV)^{-t}\sum_{i+j=r} \gamma_i \gamma_j U^{-i}V^{-j}.
\end{equation}
Fix $a\in A$ and $(u,v)\in B^2$.
Suppose first that $a+u\ne0$ and $a+v\ne0$.
Multiplying two copies of~\eqref{eq:one} and using~\eqref{eq:tay}, we obtain
\[
 1\equiv
 \left(\sum_{i=0}^{J-1}\gamma_i\frac{(T-a)^i}{U^{t+i}}\right)
 \left(\sum_{j=0}^{J-1}\gamma_j\frac{(T-a)^j}{V^{t+j}}\right)
 \equiv\sum_{r<J}(T-a)^rW_r\pmod{(T-a)^J}.
\]
Clearing denominators gives
\begin{equation}\label{eq:pair}
 (UV)^{t+J}\left(1-\sum_{r<J}(T-a)^r W_r\right)
 \equiv0\pmod{(T-a)^J}.
\end{equation}
The extra power of $UV$ ensures that~\eqref{eq:pair} holds even if $a=-u$ or $a=-v$.
Indeed, $T-a$ then divides $UV$, and each cleared summand contains the factor $(T-a)^r(UV)^{J-r}$.

Multiplying~\eqref{eq:pair} by the monomials $u^iv^j$ with $0\le i,j<e$ gives, at each order $0\le r<J$, the $e^2$ functions
\[
 u^iv^jW_r,\qquad 0\le i,j<e.
\]
We now regard $u,v$ as indeterminates again and view $K(u,v)$ as a vector space over $K=\Fp(T)$.
Thus the scalars in our linear combinations may depend on $T$ but are independent of $u,v$.

We claim that, for $1\le r<J<p$, adjoining the $e^2$ functions at order $r$ to the $K$-span of those at preceding orders increases the dimension by at most $2e-1$.
We prove this with separate degree bounds in $u$ and $v$.
For positive integers $e,f$ let $\mathcal Q(e,f)$ be the $K$-span of the monomials $u^i v^j$ with $0\le i<e$, $0\le j<f$.
For $1\le J<p$ put
\[
 \V(e,f,J)=\sum_{r=0}^{J-1}W_r\mathcal Q(e,f).
\]
Differentiating the generating function $w(Z)$ in~\eqref{eq:tay} with respect to $Z$ gives
\[
 (U-Z)(V-Z)w'(Z)=t(U+V-2Z)w(Z).
\]
Comparing coefficients of $Z^{r-1}$ yields
\begin{equation}\label{eq:rec}
 rUV W_r=(t+r-1)(U+V)W_{r-1}-(2t+r-2)W_{r-2},
 \qquad W_{-1}=0.
\end{equation}
For $1\le r<J<p$ we may divide by $r$ in $\Fp$.
Since $uv=UV-T(T+u+v)$, we obtain
\[
 uvW_r=-T(T+u+v)W_r
        +\frac{t+r-1}{r}(U+V)W_{r-1}
        -\frac{2t+r-2}{r}W_{r-2}.
\]
For $i,j\ge1$, multiply this identity by $u^{i-1}v^{j-1}$.
The terms left at order $r$ have smaller total degree in $u,v$.
Neither individual degree increases.
Induction on $r$ and then on total degree shows that $\V(e,f,J)$ is spanned by the list
\begin{equation}\label{eq:list}
 \begin{array}{@{}l@{\qquad}l@{}}
 u^i v^j W_0 & (0\le i<e,\quad 0\le j<f),\\
 u^i W_r     & (0\le i<e,\quad 1\le r<J),\\
 v^j W_r     & (1\le j<f,\quad 1\le r<J).
 \end{array}
\end{equation}
Thus we have $ef$ terms at order zero and only $e+f-1$ at each positive order, giving a list of length $ef+(J-1)(e+f-1)$.
For example, when $e=f=2$, all four multipliers $1,u,v,uv$ are available at order zero, but only $1,u,v$ are needed at positive orders.

The reduction using~\eqref{eq:rec} is $\Fp[T]$-linear, since we divide only by nonzero elements of $\Fp$.
This allows us to take remainders of the resulting polynomial coefficients in the next subsection.
More precisely, let $M_1,\ldots,M_L$ denote the functions in~\eqref{eq:list}.
For $Y_{rij}(T)\in\Fp[T]$ we may write
\[
 \sum_{r=0}^{J-1}\sum_{i=0}^{e-1}\sum_{j=0}^{f-1}
 Y_{rij}(T)u^iv^jW_r
 =\sum_{\nu=1}^L C_\nu(T)M_\nu,
\]
where each $C_\nu(T)$ is an $\Fp[T]$-linear combination of the $Y_{rij}(T)$.
\subsection{Forcing vanishing on the grid}
We seek a single polynomial that can replace $T-a$ in~\eqref{eq:pair} simultaneously for all $a\in A$.
Since $a^p=a$ and $J<p$,
\[
 T-T^p=(T-a)-(T-a)^p\equiv T-a\pmod{(T-a)^J}.
\]
Thus $T-T^p$ works in~\eqref{eq:pair} simultaneously at all $a\in A$.
Note that the high degree of $T-T^p$ will not affect the count below, since we will first reduce the coefficients $C_\nu(T)$ modulo $\prod_{a\in A}(T-a)^J$.

\begin{proposition}\label{prop:force}
Suppose $A+B\subseteq H\cup\{0\}$, $1\le e<t$ and $1\le J<p$.
If
\begin{equation}\label{eq:cost}
 \alpha>\frac{2t}{J}+4+\frac{4J}{e},
\end{equation}
then some nonzero $F\in\mathcal Q(e,e)+\V(e,e,J)$ vanishes on $B^2$.
\end{proposition}

\begin{proof}
Let $M_1,\ldots,M_L$ be the list~\eqref{eq:list} with $f=e$, so $L\le e^2+2Je$.
With $Q_{ij}\in\Fp[T]$, put
\[
 D(T)=\prod_{a\in A}(T-a)^J,\qquad
 Q=\sum_{0\le i,j<e}Q_{ij}(T)u^i v^j,\qquad
 \deg Q_{ij}<\alpha J-2(t+J).
\]
Expanding $Q$ and applying the reduction at the end of Section~\ref{sec:two}, we obtain
\[
 Q\sum_{r<J}(T-T^p)^r W_r
 =\sum_{r<J}\sum_{0\le i,j<e}
 (T-T^p)^rQ_{ij}(T)u^iv^jW_r
 =\sum_{\nu=1}^L C_\nu(T)M_\nu.
\]
Let $P_\nu$ be the remainder of $C_\nu$ modulo $D$, so that $\deg P_\nu<\alpha J$.
Since the reduction is $\Fp[T]$-linear and taking remainders modulo $D$ is $\Fp$-linear, the coefficients of the $P_\nu$ depend $\Fp$-linearly on those of the $Q_{ij}$.

Put $F=Q-\sum_{\nu=1}^L P_\nu M_\nu$.
Clearing denominators in $F$ as in~\eqref{eq:pair} gives the auxiliary polynomial
\begin{equation}\label{eq:aux}
 \Psi(T,u,v)=(UV)^{t+J}F.
\end{equation}
Indeed, by~\eqref{eq:tay} each $(UV)^{t+J}M_\nu$ is a polynomial in $T,u,v$ of degree at most $2J$ in $T$.

For any choice of $Q$, we have $D\mid\Psi(T,u,v)$ for every $(u,v)\in B^2$.
To see this, fix $u,v\in B$ and $a\in A$.
Since $P_\nu\equiv C_\nu\pmod D$ and $T-T^p\equiv T-a\pmod{(T-a)^J}$,
\[
 \Psi(T,u,v)
 \equiv (UV)^{t+J}Q
 \left(1-\sum_{r<J}(T-a)^r W_r\right)
 \equiv0\pmod{(T-a)^J},
\]
where the last congruence is~\eqref{eq:pair}.

We now seek $Q\ne0$ such that $\deg_T\Psi<\deg D=\alpha J$.
The bound on $\deg Q_{ij}$ already gives $\deg_T((UV)^{t+J}Q)<\alpha J$.
In view of the degree bound on $(UV)^{t+J}M_\nu$, it suffices to require the top $2J$ coefficients of each remainder to vanish, so that $\deg P_\nu<\alpha J-2J$.
This imposes at most $2JL$ homogeneous linear conditions, whereas by~\eqref{eq:cost} the number of unknown coefficients in $Q$ is
\[
 e^2\bigl(\alpha J-2(t+J)\bigr)>2JL.
\]
Choose any nonzero solution $Q$.
In the expansion in $U=T+u$ over $K(v)$, the powers in $Q$ are nonnegative, while those in the $M_\nu$ are negative since $e<t$.
Thus $F$ is nonzero before evaluation.

For each $(u,v)\in B^2$, the polynomial $\Psi(T,u,v)$ is divisible by $D$ and has degree less than $\deg D$, so it vanishes identically in $T$.
Since $U,V$ are nonzero in $K$, it follows that $F$ vanishes on the grid.
\end{proof}

\subsection{Differentiation on the grid}
We shall show that the conclusion of Proposition~\ref{prop:force} is impossible for positive integers $e,J$ satisfying
\begin{equation}\label{eq:range}
 \beta\le J\le t/100,\qquad eJ\le \beta^2/600.
\end{equation}
For this part of the argument $B$ may be any subset of $\Fp$ of size $\beta$.
Suppose, to the contrary, that a nonzero $F\in\mathcal Q(e,e)+\V(e,e,J)$ vanishes on $B^2$.
The relation obtained in the proof of Proposition~\ref{prop:force} may have coefficients of degree nearly $\alpha J$ in $T$.
For the argument in Section~\ref{sec:local}, we seek a relation involving only the multipliers in $v$, with coefficients of degree $O(J)$ in $T$.
To this end, we use $F$ and its derivatives to bound the rank of evaluation on $B^2$.

To allow for differentiation in $T$ and multiplication by powers of $v$, we enlarge the order bound from $J$ to $R=10J$ and the degree bound on the multipliers in $v$ from $e$ to $E=10e$.
The bound in $u$ remains $e$.
By~\eqref{eq:range},
\begin{equation}\label{eq:enlarge}
 10\beta\le R\le t/10,\qquad
 ER\le\beta^2/6,\qquad E\le\beta/60.
\end{equation}
In particular $R+E<t$ and $t+R+E<p$.

Hold $u,v$ fixed.
On the left of~\eqref{eq:tay}, differentiation in $T$ has the same effect as $-\partial/\partial Z$, so $W_r'=-(r+1)W_{r+1}$.
Consequently the functions
\begin{equation}\label{eq:many}
 v^s F^{(i)},\qquad 0\le i\le R-J,\quad 0\le s\le E-e,
\end{equation}
all lie in $\mathcal Q(e,E)+\V(e,E,R)$ and vanish on $B^2$.

They are independent over $K$ before evaluation.
Indeed, $F$ cannot lie in $\mathcal Q(e,e)$, since $e<\beta$ and interpolation on $B^2$ would give $F=0$.
Since the terms from $\V(e,e,J)$ have strictly negative powers of $U$, the lowest power of $U$ in $F$ is $U^{-d}$ for some $1\le d\le t+J-1$.
If its coefficient is $g\in K(v)$, the coefficient of $U^{-d-1}$ in $F'$ is $-dg$, since $U'=1$ and differentiating $g$ introduces no powers of $U$.
As $d+i<t+R<p$, the pole order of $F^{(i)}$ at $U=0$ is exactly $d+i$.
In any proposed dependence in~\eqref{eq:many}, the terms with largest $i$ would therefore contribute a nonzero polynomial in $v$ times the leading pole coefficient of $F^{(i)}$, a contradiction.

\subsection{A relation of low degree}
Since~\eqref{eq:many} gives at least $(R-J)(E-e)$ independent functions vanishing on $B^2$, it follows from~\eqref{eq:list} that the image of $\mathcal Q(e,E)+\V(e,E,R)$ on $B^2$ has dimension at most
\[
 2eE+R(e+E)-(R-J)(E-e)
 \le 2eE+2eR+JE<RE/3,
\]
since $e/E=J/R=1/10$ and $E/R\le1/600$.
Consider the evaluation matrix with rows indexed by $(u,v)\in B^2$ and columns given by $V^{E-1-\ell}W_r$, where $0\le\ell<E$ and $0\le r<R$.
Since $V=T+v$ has degree one in $v$, the preceding dimension bound shows that this matrix has rank less than $RE/3$ over $K$.
Dividing each row by $V^{E-1}$ gives the columns $V^{-\ell}W_r$ without changing the rank.
Each term of $(UV)^t V^{-\ell}W_r$ has total degree $-r-\ell$ in $U,V$.

\begin{lemma}\label{lem:low}
Suppose that~\eqref{eq:range} holds and that some nonzero element of $\mathcal Q(e,e)+\V(e,e,J)$ vanishes on $B^2$.
Then there are polynomials $c_{r\ell}\in\Fp[T]$ of degree at most $R+E$, not all zero, such that
\begin{equation}\label{eq:rel}
 \sum_{r=0}^{R-1}\sum_{\ell=0}^{E-1} c_{r\ell}(T)V^{-\ell}W_r=0
 \quad\text{on }B^2.
\end{equation}
\end{lemma}
\begin{proof}
It suffices to impose~\eqref{eq:rel} on a basis of the rows over $K$.
Multiplying each such row by $U^{t+R} V^{t+R+E}$ clears denominators and leaves polynomial entries of degree at most $2R+E$ in $T$ by~\eqref{eq:tay}.
Explicitly, for the row indexed by $(u,v)$ we obtain
\[
 \sum_{r,\ell} c_{r\ell}(T)
 \left(\sum_{i+j=r}\gamma_i\gamma_j
 U^{R-i}V^{R+E-\ell-j}\right)
 =0\qquad\text{in }\Fp[T].
\]
Since $\deg c_{r\ell}\le R+E$, the left side of the cleared equation has degree at most $(2R+E)+(R+E)=3R+2E$.
Comparing coefficients of $1,T,\ldots,T^{3R+2E}$ therefore gives at most $3R+2E+1$ homogeneous linear conditions over $\Fp$ per row.
As the rank is less than $RE/3$, there are fewer conditions than the $(R+E+1)RE$ unknown coefficients.
\end{proof}

\section{Nonvanishing via interpolation and the Wronskian}\label{sec:local}

We now show that the relation~\eqref{eq:rel} of Lemma~\ref{lem:low} is impossible.
In the expansion in powers of $U/V$, the first coefficients will have high multiplicity and the last ones small degree in $u$.
Interpolation in the index gives both properties for a single nonzero coefficient.

\subsection{Interpolation at a pole}
Fix polynomials $c_{r\ell}=c_{r\ell}(T)$ as in Lemma~\ref{lem:low} and put
\[
 q=\max\{r+\ell:c_{r\ell}\ne0\},\qquad N=\lfloor \beta/4\rfloor.
\]
Set $\gamma_i=0$ for $i<0$ and $c_{r\ell}=0$ outside the ranges in~\eqref{eq:rel}.
For each summand present,~\eqref{eq:tay} gives
\[
 U^{t+q}V^{t-\ell}W_r
 =U^{q-r-\ell}\sum_{j=\ell}^{r+\ell}
 \gamma_{r+\ell-j}\gamma_{j-\ell}(U/V)^j.
\]
Writing $s=q-r-\ell$ and collecting powers of $U/V$ gives the formal identity
\begin{equation}\label{eq:collect}
 U^{t+q}V^t\sum_{r,\ell}c_{r\ell}(T)V^{-\ell}W_r
   =\sum_{j=0}^q U^j V^{-j} G_j(T,u),
\end{equation}
where
\begin{equation}\label{eq:coeff}
 G_j(T,u)=
 \sum_{s=0}^{q-j}\gamma_{q-j-s}\,U^s
       \sum_{\ell=0}^{E-1}\gamma_{j-\ell}\,c_{q-s-\ell,\ell}(T).
\end{equation}
In particular $\deg_u G_j\le q-j$.

We have $\beta\le q<R+E$.
To see the lower bound, multiply~\eqref{eq:collect} by $V^q$.
This gives a polynomial of degree at most $q$ in each of $u,v$ vanishing on $B^2$.
For the largest $r$ present, its coefficient of $U^{q-r}$ is $\gamma_r\sum_\ell c_{r\ell}(T)V^{q-\ell}\ne0$, since $\gamma_r\ne0$ by~\eqref{eq:enlarge}.
Interpolation on the grid gives the claim.

To obtain the multiplicities, fix $u\in B$ and work modulo $U^{3N}=(T+u)^{3N}$.
For $v\in B\setminus\{u\}$ the factor $V$ is a unit, and the terms with $j\ge3N$ in~\eqref{eq:collect} disappear.
We are left with a polynomial in $V^{-1}$ of degree at most $3N-1<\beta-1$ vanishing at the $\beta-1$ nodes $(T+v)^{-1}$.
Differences of distinct nodes are units (their numerators are nonzero constants), so the Vandermonde matrix on any $3N$ of these nodes is invertible over the quotient ring.
Thus
\[
 U^{3N}\mid U^jG_j(T,u)\qquad(0\le j<3N).
\]
Cancelling in $\Fp[T]$ gives
\begin{equation}\label{eq:local}
 (T+u)^N\mid G_j(T,u) \qquad (u\in B,\ 0\le j<2N).
\end{equation}

\subsection{Interpolation in the coefficient index}
We claim that~\eqref{eq:local} holds for \emph{all} $0\le j\le q$. 
Modulo $U^N$ we may use the same range $0\le s<N$ in~\eqref{eq:coeff} for every $j$.
Indeed, terms with $s\ge N$ vanish modulo $U^N$, and terms with $s>q-j$ vanish since $\gamma_{q-j-s}=0$.
Only the two binomial coefficients depend on $j$. 

We use the falling factorial notation $\fall{x}{i}=x(x-1)\cdots(x-i+1)$, with $\fall{x}{0}=1$.
To interpolate in $j$, we wish to make the shifted binomial coefficients $\gamma_{x-i}$, $0\le i\le m$, polynomial in $x$ by a common rescaling (see also Mattarei~\cite[proof of Lemma~1]{Mat}). For $i\le x\le R+E$, we have
\[
 \frac{\gamma_{x-i}}{\gamma_x}
 =\frac{\fall{x}{i}}{\fall{t+x-1}{i}}.
\]
To clear the common denominator $\fall{t+x-1}{m}$, put
\[
 \rho_{m,i}(x)=\fall{x}{i}\,\fall{t+x-1-i}{m-i},
 \qquad 0\le i\le m.
\]
This polynomial has degree at most $m$.
For integers $0\le x,m\le R+E$, cancellation of factorials gives
\begin{equation}\label{eq:normal}
 \rho_{m,i}(x)=\frac{\fall{t+x-1}{m}}{\gamma_x}\,\gamma_{x-i}.
\end{equation}
Both sides vanish if $x<i$, and the factor multiplying $\gamma_{x-i}$ is both nonzero by~\eqref{eq:enlarge} and independent of $i$. 
For $u\in B$, consider the polynomial in $j$
\begin{equation}\label{eq:move}
 \sum_{s=0}^{N-1}\rho_{N-1,s}(q-j)\,U^s
        \sum_{\ell=0}^{E-1}\rho_{E-1,\ell}(j)c_{q-s-\ell,\ell}(T).
\end{equation}
By~\eqref{eq:normal}, for every integer $0\le j\le q$ the expression in~\eqref{eq:move} is a nonzero scalar multiple of $G_j(T,u)$ modulo $U^N$.
Terms with $s>q-j$ vanish automatically.
By~\eqref{eq:local}, the polynomial in~\eqref{eq:move} vanishes modulo $U^N$ at $j=0,\ldots,2N-1$.
Its degree is at most $N+E-2<2N$.
Since $2N<p$, the Vandermonde matrix on these nodes is again invertible modulo $U^N$, and the claim follows.

We can now apply~\eqref{eq:local} to the last $E$ coefficients $G_j$, indexed by $q-E+1\le j\le q$.
For these indices $\deg_u G_j\le q-j<E$, and it remains to show that at least one of the $G_j$ is nonzero.
Regard $u$ as an indeterminate again and write $G_j$ as a polynomial in $U=T+u$ over $K$.
By~\eqref{eq:coeff} and~\eqref{eq:normal}, the coefficient of $U^0$ in $G_j$ is a nonzero scalar multiple of
\[
 \sum_{\ell=0}^{E-1}\rho_{E-1,\ell}(j)c_{q-\ell,\ell}(T).
\]
This polynomial in $j$ has degree less than $E$.
Take the least $\ell_0$ with $c_{q-\ell_0,\ell_0}\ne0$, which exists by the definition of $q$.
At $j=\ell_0$ only this term survives.
It follows that the polynomial is nonzero at one of the last $E$ indices.
Fix such a $j$.
By~\eqref{eq:coeff} and the extended~\eqref{eq:local},
\begin{equation}\label{eq:G}
 G_j\ne0,\quad
 \deg_u G_j<E,\quad \deg_T G_j\le R+2E,\quad
 (T+u)^N\mid G_j(T,u)\quad(u\in B).
\end{equation}

\subsection{The Wronskian}
The polynomials $G_j(T,u)$ for $u\in B$ span a space of dimension at most $E$.
A single Wronskian bounds the number of points at which some nonzero member of this space vanishes to order at least $N$, even though the polynomial may vary with the point.
We give a self-contained proof of the required special case of the multiplicity bound of Guruswami and Kopparty~\cite[Theorem~17]{GK}.

Let $f_1,\ldots,f_b$ be a basis for the $\Fp$-span of the coefficients of $G_j$ in powers of $u$, chosen by elimination to have distinct degrees $d_1<\cdots<d_b$.
Here $1\le b\le E$ and $d_b\le R+2E<p$.
The Wronskian
\[
 \mathcal W(T)=\det\bigl(f_\nu^{(i)}(T)\bigr)_{0\le i<b,\,1\le \nu\le b}
\]
is nonzero.
Indeed, the coefficient of $T^{\sum_\nu d_\nu-\binom b2}$ is the product of the leading coefficients times $\det(\fall{d_\nu}{i})$.
The latter is the Vandermonde determinant in the $d_\nu$, since the falling factorials are monic of successive degrees, and the $d_\nu$ are distinct modulo $p$.

By~\eqref{eq:G}, $G_j\in K[u]$ is nonzero of degree
less than $E$.
Thus for at least $\beta-E$ values of $u\in B$,
$G_j(T,u)$ is a nonzero polynomial in $T$ divisible
by $(T+u)^N$.
For each such $u$ we may take it as the first basis vector.
This changes $\mathcal W$ by a nonzero scalar, and each entry of the new first column is divisible by $(T+u)^{N-E}$.
Consequently
\[
 (\beta-E)(N-E)\le\deg\mathcal W\le E(R+2E).
\]
Since $N=\lfloor \beta/4\rfloor$, $E\le \beta/60$ and $\beta\ge600$ (as $E\ge10$), the left side exceeds $\beta^2/5$.
The right side is at most $\beta^2/6+2(\beta/60)^2<\beta^2/5$ by~\eqref{eq:enlarge}.
This contradiction rules out~\eqref{eq:rel}.
In view of Lemma~\ref{lem:low}, we have proved the following result.

\begin{lemma}\label{lem:grid}
Let $B\subseteq\Fp$ have size $\beta$, and let $e,J$ be positive integers satisfying
\[
 \beta\le J\le t/100,\qquad eJ\le \beta^2/600.
\]
Then the only element of $\mathcal Q(e,e)+\V(e,e,J)$ vanishing on $B^2$ is zero.
\end{lemma}

\section{Proof of Proposition~\ref{prop:subgroup}}
\label{sec:proof}

Recall that in Proposition~\ref{prop:force} we impose multiplicity $J$ at each $a\in A$ and use the $e^2$ monomials $u^iv^j$, $0\le i,j<e$, as multipliers.
When $\alpha=|A|$ and $\beta=|B|$ are comparable, \eqref{eq:cost} suggests taking $J$ of order $t/\beta$ and $e$ of order $J/\beta$.
The resulting scale $t^2/\beta^3$ for $eJ$ matches the scale $\beta^2$ in Lemma~\ref{lem:grid} at $\beta=t^{2/5}$.

\begin{proof}[Proof of Proposition~\ref{prop:subgroup}]
Suppose that $A+B\subseteq H\cup\{0\}$ and, contrary to~\eqref{eq:contain}, that $\alpha\ge\beta\ge10t^{2/5}$, interchanging $A$ and $B$ if necessary.
By~\eqref{eq:hp}, $\beta(\beta-1)\le t$, so $\beta^2\le2t$.
Since $\beta^5\ge10^5t^2\ge25000\beta^4$, we have $\beta\ge25000$.
Put
\[
 J=\lceil 3t/\beta\rceil,\qquad
 e=\lceil 14J/\beta\rceil.
\]
Since $t/\beta\ge\beta/2$, we have $\beta\le J\le3t/\beta+1\le10t/(3\beta)\le t/100$.
In particular, $J/\beta\ge1$, so $e\le14J/\beta+1\le15J/\beta<t$.

Our choice of $J$ and $e$ gives $2t/J\le2\beta/3$ and $4J/e\le2\beta/7$.
Thus the right-hand side of~\eqref{eq:cost} is at most $20\beta/21+4<\beta\le\alpha$.

Proposition~\ref{prop:force} therefore gives a nonzero element of $\mathcal Q(e,e)+\V(e,e,J)$ vanishing on the grid.
Lemma~\ref{lem:grid} rules out such an element whenever $\beta\le J\le t/100$ and $eJ\le\beta^2/600$.
Since the first condition holds, the second must fail.
Hence
\begin{equation}\label{eq:forced}
 \beta^2<600eJ.
\end{equation}
On the other hand, applying the bounds $e\le15J/\beta$, $J\le10t/(3\beta)$, and $\beta\ge10t^{2/5}$ in turn gives
\[
 600eJ\le9000J^2/\beta
 \le10^5t^2/\beta^3\le\beta^2,
\]
contrary to~\eqref{eq:forced}.
\end{proof}

\section{Acknowledgments}
The author thanks Todd Cochrane, Craig Spencer, Chi Hoi Yip, and Semin Yoo for insightful conversations.

\section{AI Use Declaration}

The idea for the general auxiliary construction which recovers the Hanson--Petridis polynomial is due to the author, as are the idea of combining interpolation at a pole with interpolation in the coefficient index, and the overall strategy of forcing vanishing on the grid before ruling it out.
Discussions with ChatGPT Astra 6.2 and 6.3 by OpenAI contributed substantially to the development of these ideas into a proof of Proposition~\ref{prop:subgroup}, including the compatible parameter bounds in Proposition~\ref{prop:force} and Lemma~\ref{lem:grid}.
The author has checked all proofs and takes full responsibility for the content of the manuscript.
\par
\linespread{1.0}\selectfont


\begin{thebibliography}{99}

\bibitem{Ban}
A. S. Bandeira, \emph{Ten lectures and forty-two open problems in the mathematics of data science}, lecture notes (2016).
\url{https://people.math.ethz.ch/~abandeira/TenLecturesFortyTwoProblems.pdf}.

\bibitem{CCS}
A. Cochrane, T. Cochrane and C. Spencer, \emph{Stepanov's method and uniform sumset estimates in arbitrary finite fields}, \href{https://arxiv.org/abs/2611.28533v1}{arXiv:2611.28533v1}, (2026).

\bibitem{CYY}
A. Cochrane, C. H. Yip and S. Yoo, \emph{Additive decompositions of multiplicative subgroups via differential identities}, \href{https://arxiv.org/abs/2608.02568v3}{arXiv:2608.02568v3}, (2026).

\bibitem{CL}
E. Croot and V. F. Lev, \emph{Open problems in additive combinatorics}, in \emph{Additive Combinatorics}, CRM Proc. Lecture Notes \textbf{43} (2007), 207--233.
\url{https://doi.org/10.1090/crmp/043/10}.

\bibitem{DBSW}
D. Di Benedetto, J. Solymosi and E. P. White, \emph{On the directions determined by a Cartesian product in an affine Galois plane}, Combinatorica \textbf{41} (2021), 755--763.
\url{https://doi.org/10.1007/s00493-020-4516-z}.

\bibitem{GK}
V. Guruswami and S. Kopparty, \emph{Explicit subspace designs}, Combinatorica \textbf{36} (2016), 161--185.
\url{https://doi.org/10.1007/s00493-014-3169-1}.

\bibitem{H}
G. Hagi, \emph{A $p^{1/3+o(1)}$ bound for cliques in prime Paley graphs}, \href{https://hexagonmath.org/2612.06635v1}{hexagon:2612.06635v1}, (2026).

\bibitem{HP}
B. Hanson and G. Petridis, \emph{Refined estimates concerning sumsets contained in the roots of unity}, Proc. London Math. Soc. (3) \textbf{122} (2021), 353--358.
\url{https://doi.org/10.1112/plms.12322}.

\bibitem{HPVZ}
Z. Hunter, C. Pohoata, J. Verstraete and S. Zhang, \emph{Large point-line matchings and small Nikodym sets}, \href{https://arxiv.org/abs/2601.19879v1}{arXiv:2601.19879v1}, (2026).

\bibitem{Kalm}
A. Kalmynin, \emph{On additive irreducibility of multiplicative subgroups}, \href{https://arxiv.org/abs/2504.10202v2}{arXiv:2504.10202v2}, (2025).

\bibitem{KYY}
S. Kim, C. H. Yip and S. Yoo, \emph{Multiplicative irreducibility of shifted multiplicative subgroups}, J. Lond. Math. Soc. (2) \textbf{114} (2026), no.~3, e70688.
\url{https://doi.org/10.1112/jlms.70688}.

\bibitem{Kun}
D. Kunisky, \emph{The clique number of the Paley graph of sufficiently large prime order $p$ is at most $0.583\sqrt p$}, \href{https://hexagonmath.org/2612.03978v1}{hexagon:2612.03978v1}, (2026).

\bibitem{KY}
D. Kunisky and X. Yu,
\emph{A degree 4 sum-of-squares lower bound for the clique number of the Paley graph},
\emph{38th Computational Complexity Conference (CCC 2023)},
Leibniz Int. Proc. Inform. \textbf{264} (2023), 30:1--30:25.
\url{https://doi.org/10.4230/LIPIcs.CCC.2023.30}.

\bibitem{Mat}
S. Mattarei, \emph{Root multiplicities and number of nonzero
coefficients of a polynomial}, J. Algebra Appl. \textbf{6} (2007), no.~3, 469--475. 
\href{https://doi.org/10.1142/S0219498807002338}{doi:10.1142/S0219498807002338}.

\bibitem{RT}
M. Rudnev and F. Tyrrell, \emph{Multiplicative subgroups of prime fields are not sumsets}, \href{https://arxiv.org/abs/2607.24270v2}{arXiv:2607.24270v2}, (2026).

\bibitem{Step}
S. A. Stepanov, \emph{On the number of points of a hyperelliptic curve over a finite prime field}, Math. USSR-Izv. \textbf{3} (1969), 1103--1114.
\url{https://doi.org/10.1070/IM1969v003n05ABEH000834}.

\bibitem{Vin}
I. M. Vinogradov, \emph{Elements of Number Theory}, translated by S. Kravetz, Dover Publications, New York, 1954.

\end{thebibliography}
\end{document}